\documentclass{amsart}
\usepackage{amsmath}
\usepackage{amsthm}
\usepackage{amssymb}
\usepackage[utf8]{inputenc}
\usepackage[english]{babel}
\usepackage[colorlinks=true]{hyperref}
\usepackage[autostyle]{csquotes}
\usepackage[shortlabels]{enumitem}
\usepackage{xspace}
\usepackage{xcolor}
\usepackage{mathtools}
\usepackage{mathrsfs}
\usepackage{tikz-cd}
\usepackage{graphicx}
\usepackage{comment}
\usepackage[T1]{fontenc}

\theoremstyle{definition}
\newtheorem{defn}{Definition}[section]
\newtheorem{example}[defn]{Example}

\newtheorem{remark}[defn]{Remark}
\theoremstyle{plain}
\newtheorem{lemma}[defn]{Lemma}
\newtheorem{proposition}[defn]{Proposition}
\newtheorem{theorem}[defn]{Theorem}
\newtheorem{corollary}[defn]{Corollary}

\DeclareMathOperator{\Homeo}{Homeo}

\DeclareMathOperator{\SU}{SU}
\DeclareMathOperator{\SO}{SO}
\DeclareMathOperator{\Sp}{Sp}
\DeclareMathOperator{\U}{U}
\DeclareMathOperator{\Or}{O}
\DeclareMathOperator{\diag}{\mathrm{diag}}

\newcommand{\SUi}{\SU(\infty)}
\newcommand{\SOi}{\SO(\infty)}
\newcommand{\Spi}{\Sp(\infty)}
\newcommand{\Ui}{\U(\infty)}
\newcommand{\Oi}{\Or(\infty)}

\DeclareMathOperator*{\bigdelta}{\scalebox{1.3}{$\Delta$}}

\begin{document}

\title[Dynamics of classical matrix groups and free flows of $k_\omega$-groups]{On the topological dynamics of classical matrix groups and free flows of $k_\omega$-groups}

\author{Alessandro Codenotti}
\address{Dipartimento di Matematica, Universit\`{a} di Bologna, Piazza di
Porta S. Donato, 5, 40126 Bologna,\ Italy}
\email{alessandro.codenotti@unibo.it}
\urladdr{https://sites.google.com/view/alessandro-codenotti/}

\author{Thorger Gei\ss}
\address{FB Mathematik und Informatik, Universität Münster, Einsteinstraße 62, 48149 Münster, Germany}
\email{tgeiss@uni-muenster.de}
\urladdr{https://thorgergeiss.gitlab.io/}

\author{Martino Lupini}
\address{Dipartimento di Matematica, Universit\`{a} di Bologna, Piazza di
Porta S. Donato, 5, 40126 Bologna,\ Italy}
\email{martino.lupini@unibo.it}
\urladdr{http://www.lupini.org/}

\thanks{Alessandro Codenotti and Martino Lupini were partially supported by the Starting Grant 101077154
\textquotedblleft Definable Algebraic Topology\textquotedblright\ from the
European Research Council, the Universit\'{e} Paris Cit\'{e}, the Gruppo
Nazionale per le Strutture Algebriche, Geometriche e le loro Applicazioni
(GNSAGA) of the Istituto Nazionale di Alta Matematica (INDAM), and the
University of Bologna. Thorger Gei\ss\xspace was funded by the Deutsche Forschungsgemeinschaft (DFG, German Research Foundation) – Project-ID 427320536 – SFB 1442, as well as under Germany’s Excellence Strategy EXC2044/2–390685587, Mathematics Münster: Dynamics–Geometry–Structure.}
\subjclass[2020]{Primary: 22A05, 37B05; Secondary 55P91, 22C05}
\keywords{$k_\omega$-groups, free action on compact space, universal minimal flows, extreme amenability, free Boolean topological groups}
\date{December 22, 2026}

\begin{abstract}
    The purpose of this paper is twofold: answering the question of Pestov whether every $k_\omega$-group admits a free action on a compact space, and studying the dynamical properties of some direct limits of compact Lie groups. We give a negative answer to the first question, by showing that the identity component of the free Boolean topological group over $[0,1]$ is extremely amenable and thus admits no free action on a compact space, despite being an Abelian $k_\omega$-group. Towards the second goal, we show, answering another question of Pestov, that the groups $\SUi$, $\SOi$ and $\Spi$ are not extremely amenable and have nonmetrizable universal minimal flows. We then show that none of these groups act freely on a compact space, providing further examples of $k_\omega$-groups admitting no free action on a compact space.
\end{abstract}

\maketitle

\tableofcontents

\section{Introduction}
All topological groups and spaces are assumed to be Hausdorff. Given a topological group $G$, a $G$\emph{-flow} (or simply a flow if $G$ is clear) is a continuous action $G\curvearrowright X$ on a nonempty compact space $X$. A $G$-flow $X$ is called \emph{minimal} if the orbit $Gx$ is dense in $X$ for every $x\in X$, or equivalently if there are no proper $G$-subflows, that is nonempty closed $G$-invariant subspaces of $X$. A \emph{morphism} of $G$-flows $X$ and $Y$ is a continuous, $G$-equivariant map $X\to Y$. When $Y$ is minimal, such a morphism is necessarily surjective and $Y$ is also called a \emph{factor} of $X$. By a classical result of Ellis \cite{ellis1960universal}, every topological group $G$ has a universal minimal flow $M(G)$, which is unique up to isomorphism of $G$-flows, characterized by being a minimal $G$-flow that has every other minimal $G$-flow as a factor. Many familiar groups, including all noncompact, locally compact groups, have nonmetrizable universal minimal flows \cite[Theorem A2.2]{KPT}, while at the opposite end of the spectrum there are groups with trivial minimal dynamics: a group $G$ is called \emph{extremely amenable} if its universal minimal flow is a singleton, or equivalently if every $G$-flow has a fixed point.

The first objective of this paper is giving a negative answer to the question of whether every (Abelian) $k_\omega$-group admits a free action on a compact space, explicitly asked in \cite[Question 4]{pestov2007forty} (\cite[Question 5]{pestov2007forty} in the Abelian case). Recall that a topological space $X$ is called a $k_\omega$\emph{-space} if there exists a countable sequence of compact subspaces $(K_n)_{n\in\mathbb N}$ such that $X=\bigcup_{n\in\mathbb N} K_n$ and such that $A\subseteq X$ is closed if and only if $A\cap K_n$ is closed for every $n$. A $k_\omega$-group is simply a topological group which is a $k_\omega$-space. A classical result due to Veech shows that every locally compact group acts freely on a compact space \cite{veech1977topological}; some extensions of Veech's theorem have been established \cite[Theorem 4.2]{pestov1998free}, \cite[Corollary 5.7.1]{dai2023veech} and it is natural to ask whether Veech's theorem can be extended to $k_\omega$-groups. This question becomes particularly interesting in light of the following chain of implications: a longstanding open problem in combinatorial number theory, known as Katznelson's question \cite{katznelson2001chromatic}, asks whether $S-S$ must be a Bohr neighborhood of $0$ in $\mathbb Z$, whenever $S\subseteq\mathbb Z$ is syndetic. A question in topological dynamics, known as Glasner's problem \cite{glasner1998minimal}, asks whether there exists a topological group which is monothetic and minimally almost periodic, but not extremely amenable. It is known that a positive answer to the question of whether every $k_\omega$-group acts freely on a compact space would imply a positive answer to Glasner's problem, which in turn would imply a negative answer to Katznelson's question (see \cite[page 61]{pestov2006dynamics}). We show in Section \ref{section: Abelian case} that there exists an Abelian $k_\omega$-group admitting no free action on a compact space, by showing the stronger fact that there exists an extremely amenable, Abelian $k_\omega$-group, thus answering negatively both Question 4 and Question 5 of \cite{pestov2007forty}. The main result of this section is the following, reproduced below as Corollary \ref{cor: there is an Abelian, k_omega, extremely amenable group}:
\begin{theorem}\label{thm from introduction: abelian example}
    There exists an extremely amenable, Abelian $k_\omega$-group.
\end{theorem}
This will be proven by showing that $B([0,1])^0$, the identity component of the free Boolean group over $[0,1]$, has the desired list of properties. The Abelianness of $B([0,1])^0$ is obvious, since all of its elements have order $2$, and being a $k_\omega$-group is easy to check, but we will use Borsuk--Ulam techniques (see Proposition \ref{prop: fixed point in action of weakly contractible groups} and Theorem \ref{thm: extreme amenability in abelian case} for the precise results used) to prove its extreme amenability. This is not the first application of Borsuk--Ulam results to establish the extreme amenability of a topological group; indeed, such a strategy has been successfully employed in \cite{farah2008extreme}.

The second objective of this paper is to study the dynamical properties of some direct limits of compact Lie groups, which, as will become clear later, exhibit completely different dynamical behavior compared to the compact groups they are built from. Let $\SU(n)$ be the special unitary group of degree $n$, that is the Lie group of $n\times n$ complex unitary matrices with determinant $1$ and let $\SUi=\varinjlim\SU(n)$ be the direct limit of the $\SU(n)$. Explicitly the embedding $\SU(n)\to\SU(n+1)$ is given by $A\mapsto\diag(A,1)$ and $\SUi$ is equipped with the final topology: $X\subseteq\SUi$ is closed if and only if $X\cap\SU(n)$ is closed for every $n$ (note that, since each $\SU(n)$ is (locally) compact, the final topology on $\SU(\infty)$ agrees with the direct limit in the category of topological groups, cf. \cite[Theorem 2.7]{TatsuumaShimomuraHirai1998}). Analogously consider $\SOi$, the direct limit of the real special orthogonal groups $\SO(n)$, and $\Spi$, the direct limit of the quaternionic unitary groups $\Sp(n)$. The goal of Section \ref{section: SU(infty) is not extremely amenable} is showing the following, reproduced below in two parts as Corollary \ref{cor: non-extreme amenability of SU(infinity) and friends} and Corollary \ref{cor: SUi, SOi and Spi have nonmetrizable UMF}, which answers \cite[Question 19]{pestov2007forty} in the negative:

\begin{theorem}\label{thm from introduction: not EA}
    The groups $\SUi$, $\SOi$ and $\Spi$ have nonmetrizable universal minimal flows. In particular, they are not extremely amenable.
\end{theorem}
The non-extreme amenability of these three direct limits will be obtained as a consequence of a general result (see Theorem \ref{thm: inducitve limit is not extremely amenable} below) whose proof will use a construction of smooth actions of compact Lie groups due to Oliver, and their triangulability as established by Illman.

We will then use a criterion due to Zucker \cite{zucker2018direct} to establish a sufficient condition for the nonmetrizability of the universal minimal flow of a $k_\omega$-group in terms of the existence of meager orbits (see Theorem \ref{thm: nonmetrizable UMF for k_omega groups} for a precise statement). As an application, we will prove that the universal minimal flows of $\SUi$, $\SOi$ and $\Spi$ are not only nontrivial, but that they are not even metrizable, completing the proof of Theorem \ref{thm from introduction: not EA}. We conclude this section by discussing the case of $\Ui$ and $\Oi$. These two groups are easily seen to not be extremely amenable and we prove, through a small modification of the results used for their special counterparts, that they nonetheless have nonmetrizable universal minimal flows.

In Section \ref{section: SU(infty) does not act freely on a compact space}, by using homotopy-theoretic methods, we will prove a Borsuk--Ulam result for $\SUi$ (see Lemma \ref{lemma: borsuk-Ulam style lemma for SU(infty)}). In particular, we will obtain that every $\SUi$-flow has fixed points for every prime torsion element, which implies that the action is not free. Analogous arguments apply to $\SOi$ and $\Spi$. These three groups are thus additional examples of $k_\omega$-groups admitting no free action on a compact space. The main result of this section is the following, reproduced below as Corollary \ref{cor: SUi, SOi and Spi have no free action on a compact space}, which will be a consequence of the more general Theorem \ref{thm: SU(infty) does not act freely on a compact space}:
\begin{theorem}\label{thm from introduction: SU(infty) has no free action on compact space}
    The groups $\SUi$, $\SOi$ and $\Spi$ admit no free action on a compact space.
\end{theorem}

It follows immediately from Theorem \ref{thm from introduction: SU(infty) has no free action on compact space} that $\Ui$ and $\Oi$ admit no free action on a compact space either, since they contain $\SUi$ and $\SOi$, respectively, as embedded subgroups.

\subsection{Outline} Section \ref{section: preliminaries} is devoted to preliminaries on topological groups, in particular compact Lie groups, and their flows. Section \ref{section: Abelian case} contains the first example of a $k_\omega$-group admitting no free action on a compact space. This section is self-contained and independent of the rest of the paper. In Section \ref{section: SU(infty) is not extremely amenable}, we study the minimal flows of some direct limits of compact Lie groups. In particular, we show that $\SUi$, $\SOi$ and $\Spi$ are not extremely amenable and have nonmetrizable universal minimal flows. In Section \ref{section: SU(infty) does not act freely on a compact space}, we show that $\SUi$, $\SOi$, $\Spi$, $\Oi$ and $\Ui$ are additional examples of $k_\omega$-groups admitting no free actions on a compact space. This section uses more advanced techniques from homotopy theory, particularly extensions of the Sullivan conjecture. The paper is concluded by two appendices. In Appendix \ref{section: Bohr compactifications}, we give a proof that $\SUi$, $\SOi$ and $\Spi$ are minimally almost periodic. This fact, which is needed in Section \ref{section: SU(infty) is not extremely amenable}, is surely folklore, but a proof is included for completeness. In Appendix \ref{section: Polish towers}, we give a criterion for the nonmetrizability of the universal minimal flow of a topological group equipped with the final topology with respect to a filtration by Polish subgroups. This criterion, a generalization of Theorem \ref{thm in appendix: nonmetrizable UMF if meager orbits}, is not needed in the paper, but it is of independent interest.

\subsection*{AI disclosure}
GPT 6.2 Astra (OpenAI) produced most of the initial proofs for the main results presented in this paper. Most notably, the idea of exploiting Oliver's result in Section \ref{section: SU(infty) is not extremely amenable} as well as the application of Borsuk--Ulam techniques and extensions of the Sullivan conjecture to topological dynamics in Sections \ref{section: Abelian case} and \ref{section: SU(infty) does not act freely on a compact space}, which originated in \cite{farah2008extreme} and \cite{dranishnikov2025free}, respectively, but were new to the authors, were suggested by AI. The arguments were subsequently rewritten and refined by the authors. This paper contains no AI-generated text.

\section{Preliminaries}\label{section: preliminaries}

In this section, we fix some notation, which is mostly standard, and recall some results from the theory of compact Lie groups that will be used in the following. Given a topological group $G$ we denote by $G^0$ the connected component of the identity in $G$. Given a $G$-flow $G\curvearrowright X$ and a subgroup $H\leq G$ we denote by $X^H$ the set of $H$-fixed points in $X$, that is $$X^H=\{x\in X\mid hx=x\text{ for every }h\in H\}.$$
The $n$-dimensional unit disk will be denoted by $D^n$ and its boundary, the $(n-1)$-dimensional sphere, will be denoted by $S^{n-1}$. The compact Lie group of $n\times n$ complex unitary matrices is denoted by $\U(n)$, and its subgroup consisting of matrices with determinant $1$ is denoted $\SU(n)$. The compact Lie group of $n\times n$ real orthogonal matrices is denoted by $\Or(n)$, and its subgroup consisting of matrices with determinant $1$ is denoted $\SO(n)$. Finally, the compact Lie group of $n\times n$ quaternionic unitary matrices is denoted $\Sp(n)$. The stable groups $\Ui$, $\SUi$, $\Oi$, $\SOi$ and $\Spi$ are the direct limit of the groups $\U(n)$, $\SU(n)$, $\Or(n)$, $\SO(n)$ and $\Sp(n)$ with respect to the standard inclusions $A\mapsto\diag(A,1)$, respectively.

\subsection{Constructing actions of a direct limit of groups}
We include some details of the following standard construction to obtain a flow of $G=\bigcup_{i\in\mathbb N} G_i$ from a series of flows of $G_i$ with appropriate equivariant projections for completeness.

\begin{lemma}\label{lemma: G-action on inverse limit}
    Let $G=\bigcup_{i\in\mathbb N} G_i$ be a union of locally compact topological groups with $G_i\leq G_{i+1}$, equipped with the final topology. Then $G$ is a topological group. If, for every $i$, $X_i$ is a $G_i$-flow and $f_i\colon X_{i+1}\to X_i$ a morphism of $G_i$-flows, where $G_i$ acts on $X_{i+1}$ by restricting the $G_{i+1}$-action, then $X=\varprojlim_i (X_i,f_i)$ is a $G$-flow. 
\end{lemma}
\begin{proof}
    It is an instance of \cite[Theorem 2.7]{TatsuumaShimomuraHirai1998} that, whenever $G=\bigcup_{i\in\mathbb N} G_i$ is a countable union of locally compact topological groups with $G_i\leq G_{i+1}$, the final topology on $G$ with respect to the filtration $(G_i)_{i\in\mathbb N}$ is a group topology on $G$. By definition $X$ is the subspace of $\prod_{i\in\mathbb N} X_i$ consisting of sequences $(x_i)_{i\in\mathbb N}$ with $f_i(x_{i+1})=x_i$ for every $i\geq 0$, which is a closed subspace of a product of compact spaces, so that $X$ is itself compact. Moreover, $X$ is nonempty, being an inverse limit of nonempty compact spaces.
    
    For $i<j$ let $f_{i,j}\colon X_j\to X_i$ be the composition $f_i\circ f_{i+1}\circ\cdots\circ f_{j-1}$ and let $f_{i,i}=\mathrm{Id}_{X_i}$. For $g\in G_m$ and $x\in X$, we define $gx\in X$ by
    \begin{equation}\label{eq: action}
    (gx)_n=\begin{cases} gx_n, & n\geq m,\\
    f_{n,m}(gx_m), & n<m.
    \end{cases}
    \end{equation}
    It is easy to see that this definition only depends on the element $g\in G$, and that this defines a $G$-action, by the equivariance of the bonding maps $f_i$. For a fixed $m\in\mathbb N$, the action $G_m\curvearrowright X$ defined by \eqref{eq: action} is continuous, thus inducing a continuous map $\rho_m\colon G_m\to\Homeo(X)$ (the latter is equipped with the compact-open topology). The maps $(\rho_n)_{n\in\mathbb N}$ agree on the overlaps of their domains, so that they glue together into a map $\rho\colon G\to\Homeo(X)$, which is continuous since $G$ is equipped with the final topology with respect to the filtration $(G_i)_{i\in\mathbb N}$, hence the action $G\curvearrowright X$ is continuous by (local) compactness of $X$.
\end{proof}

\subsection{Smooth actions of compact Lie groups}
We need some results from the theory of smooth actions of compact Lie groups, starting with the notion of a $G$-CW complex, see e.g. \cite[Chapter II.1]{tomDieck1987} for a textbook account.

\begin{defn}
    Let $G$ be a topological group. A $G$-CW complex is a $G$-space $X$ written as an increasing union of skeleta $X_0\subseteq X_1\subseteq\ldots\subseteq X$, where:
    \begin{itemize}
        \item The $0$-skeleton $X_0$ is a $G$-space that can be written as a disjoint union of $G$-orbits of the form $G/H$ for closed subgroups $H\leq G$.
        \item The $n$-skeleton $X_n$ is a $G$-space obtained by attaching $n$-dimensional cells of the form $G/H\times D^n$, for closed subgroups $H\leq G$, to the $(n-1)$-skeleton $X_{n-1}$ through $G$-equivariant attaching maps $G/H\times S^{n-1}\to X_{n-1}$.
        \item The $G$-space $X$ is equipped with the final topology with respect to the filtration $(X_n)_{n\in\mathbb N}$.
    \end{itemize}
    The quotient $X/G$ inherits the structure of a CW complex in the usual sense.
\end{defn}
\begin{remark}\label{remark: attaching maps in G-CW-complex}
    Note that, by equivariance, the attaching maps are equivalently determined by the restrictions $S^{n-1}=\{H/H\}\times S^{n-1}\to X_{n-1}^H$ to the $H$-fixed points. This will be tacitly used throughout.
\end{remark}

The cyclic group $C_p$ of order $p$ is an example of a compact Lie group (with the discrete topology). We recall an important class of examples of $C_p$-CW complexes.

\begin{example}\label{ex: equivariant spheres}
    Fix a prime $p$. For any natural number $n$ and integers $q_1,\dotsc,q_n$ coprime to $p$, the group $C_p$ acts freely on $S^{2n-1}\subseteq\mathbb C^n$ via $$(z_1,\dotsc,z_n)\mapsto(e^{2\pi iq_1/p}z_1,\dotsc,e^{2\pi iq_n/p}z_n).$$
    The sphere $S^{2n-1}$ then admits the structure of a $C_p$-CW complex with one free $C_p$-cell in every dimension $k=0,\dotsc,2n-1$ (see \cite[Section 8]{Franz1935} or \cite[Example 2.43]{Hatcher2002} for a textbook account). The quotient $S^{2n-1}/C_p$ is a generalized lens space.

    For $p=2$, this action is the antipodal action and exists on the sphere $S^n$ in any dimension. It always admits the structure of a $C_2$-CW complex with one free $C_2$-cell in every dimension $k=0,\dotsc,n$ and $S^n/C_2$ is the real projective space $\mathbb{RP}^n$.
\end{example}

While in general a $G$-space $X$ doesn't have to admit a $G$-CW complex structure, smooth actions of compact Lie groups on manifolds always do, as a consequence of the celebrated triangulation for smooth actions of compact Lie groups, a fundamental result by Illman \cite{Illman1983}.

\begin{theorem}[\protect{\cite[Corollary 7.2]{Illman1983}}]\label{thm: illman G-CW complex structure}
    Let $G$ be a compact Lie group and let $M$ be a smooth manifold, with or without boundary, on which $G$ acts smoothly. Then $M$ admits the structure of a $G$-CW complex.
\end{theorem}

Finally, to prove Theorem \ref{thm: inducitve limit is not extremely amenable} later on, we will employ the following construction of smooth Lie group actions on disks by Oliver \cite{Oliver1976}.

\begin{defn}
    For a compact Lie group $G$, let $$\mathscr{F}(G)=\{H\leq G\mid H\text{ is closed, }H^0 \text{ is a torus, } H/H^0\text{ is solvable}\}.$$
    If $K\leq H\leq G$ is an inclusion of closed subgroups, we have
    \begin{equation}
        K\in\mathscr F(H)\iff K\in\mathscr F(G). \label{eq: inclusion of mathscr F}
    \end{equation}
\end{defn}

\begin{theorem}[\protect{\cite[Theorem 4 and Proposition 8]{Oliver1976}}]\label{thm: fixed point free actions by Oliver}
    Let $G$ be a compact Lie group. Then there exists a smooth $G$-action on a topological disk $D_G$ such that, for every closed subgroup $H\leq G$,
    $$D^H_G\text{ is a topological disk, if }H\in\mathscr F(G),\quad\quad D^H_G=\varnothing,\text{ otherwise}.$$
\end{theorem}

\section{\texorpdfstring{An extremely amenable, Abelian $k_\omega$-group}{An extremely amenable, Abelian k_omega-group}}\label{section: Abelian case}

In this section, we prove a simple algebro-topological obstruction to acting freely on a compact space and obtain as a corollary an example of an Abelian $k_\omega$-group with no free action on a compact space. In fact, this example is extremely amenable.

Recall that a topological space $X$ is called \emph{weakly contractible} if it is path-connected and $\pi_k(X)=0$ for every $k\geq 1$.

\begin{proposition}\label{prop: fixed point in action of weakly contractible groups}
    Let $G$ be a weakly contractible topological group and let $a\in G$ have order $p$ for some prime $p$. Then every $G$-flow has a point fixed by $a$. In particular, $G$ admits no free action on a compact space.
\end{proposition}
\begin{proof}
     For any $N$, we consider a $C_p$-CW complex $S^{2N-1}$ as in Example \ref{ex: equivariant spheres}, and $G$ as a (free) $C_p$-space via the left multiplication by $a$. We construct a $C_p$-equivariant map $S^{2N-1}\to G$ by obstruction theory (cf. the argument in \cite[bottom of p. 68]{Dold1983}): Any choice of point in $G$ induces a $C_p$-equivariant map $C_p\to G$ on the $0$-skeleton. Inductively, suppose that we have defined our map on the $(k-1)$-skeleton and want to extend it to the $k$-skeleton. For the unique $k$-cell $C_p\times D^k$, the attaching map and previous stage define a $C_p$-equivariant map $C_p\times S^{k-1}\to G$. To extend this $C_p$-equivariantly along the inclusion $C_p\times S^{k-1}\subseteq C_p\times D^k$ is, by equivariance, equivalent to extending the restriction $S^{k-1}\to G$ along the inclusion $S^{k-1}\subseteq D^k$. As $G$ is weakly contractible by assumption, this is always possible.

    Assume now that $X$ is a $G$-flow with no $a$-fixed point. Since $X$ is completely regular, its points are separated by continuous real-valued functions. Using that $X$ is compact, we can then find finitely many functions $u=(u_1,\ldots, u_n)\colon X\to\mathbb R^n$ such that $u(x)\neq u(ax)$ for all $x\in X$. Let $V$ be the real vector space $\{(v_1,\dotsc,v_p)\in(\mathbb R^n)^p\vert v_1+\dotsc+v_p=0\}$ equipped with the $C_p$-action given by permuting the indices. Fixing some $x_0\in X$, we obtain a continuous, $C_p$-equivariant function
    $$G\rightarrow S(V),\,g\mapsto\frac{(u(a^{i+1}gx_0)-u(a^igx_0))_{i=0,\dotsc,p-1}}{\lVert (u(a^{i+1}gx_0)-u(a^igx_0))_{i=0,\dotsc,p-1}\rVert}.$$
    Then, picking a sufficiently large $N$ such that $2N-1>(p-1)n-1$, we may compose with the $C_p$-equivariant map $S^{2N-1}\to G$ that we have constructed in the previous paragraph to obtain a $C_p$-equivariant map $S^{2N-1}\to S(V)\cong S^{(p-1)n-1}$, contradicting Dold's generalization of the Borsuk--Ulam theorem \cite{Dold1983}. Thus, there exists a point of $X$ that is fixed by $a$.
\end{proof}
\begin{remark}
    For the prime $p=2$ (which is the only case used in the main example), the proof slightly simplifies: the sphere $S^n$ admits the structure of a free $C_2$-CW complex for the antipodal action in any dimension, and the final contradiction only needs the classical Borsuk--Ulam theorem.
\end{remark}
\begin{remark}
    The first half of the above proof could be further subsumed by using Dold's arguments. Indeed, the connectivity of $G$ is infinite whereas the dimension of $S(V)$ is finite, so \cite[Remark on p. 68]{Dold1983} directly precludes the existence of a $C_p$-equivariant map $G\to S(V)$. We have given the above proof in the current form to make it more self-contained, and so that it reduces to the classical Borsuk--Ulam theorem for the prime $p=2$, as in the previous remark.
\end{remark}
\begin{remark}\label{remark: reduced regular representation}
    For odd primes $p$, the $C_p$-representation $V$ decomposes as a direct sum of the $C_p$-representations $\mathbb C\to\mathbb C,\,z\mapsto e^{2\pi ik/p}z$ for $k=1,\dotsc,(p-1)/2$ (these are precisely the nontrivial irreducible real $C_p$-representations), e.g. by linear algebra. It follows that $S(V)\cong S^{(p-1)n-1}$ \textit{as $C_p$-spaces}, the latter equipped with the action of Example \ref{ex: equivariant spheres} for the parameters $(1,\dotsc,1,2,\dotsc,2,\dotsc,(p-1)/2,\dotsc,(p-1)/2)$ (each number appearing $n$ times). For the prime $p=2$, the identification $S(V)\cong S^{n-1}$, the latter equippped with the antipodal action, is evident.
\end{remark}

The following corollary will not be used, but is an interesting structural consequence.

\begin{corollary}
    Let $G$ be a weakly contractible, locally compact topological group. Then $G$ is torsion-free.
\end{corollary}
\begin{proof}
    There exists a free $G$-flow by Veech's Theorem \cite{veech1977topological}, so it immediately follows from Proposition \ref{prop: fixed point in action of weakly contractible groups} that $G$ does not have elements of order $p$ for any prime $p$.
\end{proof}

In contrast with the locally compact case, there exist topological groups which contain elements of order $2$ and are (weakly) contractible, such as $U(\ell^2)$, the unitary group of the separable Hilbert space. When equipped with the strong operator topology, this group is contractible \cite[Lemme 3]{DixmierChamps} and extremely amenable \cite{gromov1983topological}, in particular it admits no free action on a compact space. When equipped with the norm topology, this group is contractible \cite{kuiper1965homotopy}, but it is not amenable \cite[Proposition 2]{deLaHarpe1973Moyennabilite}. Nonetheless, the following is an immediate consequence of Proposition \ref{prop: fixed point in action of weakly contractible groups}.

\begin{corollary}
    The group $U(\ell^2)$, equipped with the norm topology, admits no free action on a compact space.\qed
\end{corollary}

The following consequence for Abelian groups will be used to prove the main result of this section.

\begin{theorem}\label{thm: extreme amenability in abelian case}
    Let $G$ be a weakly contractible, Abelian topological group and let $X$ be a $G$-flow. Then there exists an $x\in X$ which is fixed by every element of $G$ of order $2$. In particular, if $G$ is a weakly contractible, Boolean topological group, then $G$ is extremely amenable.
\end{theorem}
\begin{proof}
    If $G$ is Abelian and $X$ is a $G$-flow, then, for every $a\in G$, the subspace $X^{\langle a\rangle}$ of $a$-fixed points is closed and $G$-invariant. Iterating Proposition \ref{prop: fixed point in action of weakly contractible groups}, we obtain that the intersection $X^{\langle a_1\rangle}\cap\dotsc\cap X^{\langle a_n\rangle}$ is non-empty for every finite set of elements $a_1,\dotsc,a_n\in G$ of order $2$. By compactness, the set of points $$\bigcap\{X^{\langle a\rangle}\mid a\in G, a\text{ has order }2\},$$ which are fixed by every element of order $2$ in $G$, is also nonempty. If $G$ is Boolean, this means that every $G$-flow admits a fixed point, i.e. $G$ is extremely amenable.
\end{proof}

\begin{example}\label{example: free boolean topological group over [0,1]}
    Let $G=B([0,1])$ be the free Boolean topological group over $[0,1]$ and let $G^0=B([0,1])^0$ be the connected component of the identity in $G$. As an abstract group, $G$ is isomorphic to the set of finite subsets of $[0,1]$ with symmetric difference as group operation; we refer the reader to \cite{sipacheva2015free} for the details of its topology and construction. The topological group $G$ enjoys the following universal property: $[0,1]$ is embedded as a subspace into $G$, and every continuous map $[0,1]\to B$ to a Boolean topological group uniquely extends to a continuous group homomorphism $G\to B$. It follows from \cite[Proposition 9]{sipacheva2015free} that $G$ has two connected components, and that $G^0$ consists of the finite subsets of $[0,1]$ with even cardinality. 

    Note that $G$ is a $k_\omega$-group, since $A([0,1])$, the free Abelian topological group over $[0,1]$, is a $k_\omega$-group by \cite[Theorem 7.4.1]{arhangel2008topological}, and $G$ is a quotient of $A([0,1])$ as explained in \cite{sipacheva2015free}. It follows that $G^0$ is also a $k_\omega$-group, being closed in $G$. More concretely, for every $n$, let $G^0_n\subseteq G^0$ be the set of finite subsets of $[0,1]$ with even cardinality at most $2n$. The subspace $G^0_n$ is compact, being the image of the continuous map $[0,1]^{2n}\to G^0$, $(x_1,\ldots,x_{2n})\mapsto\{x_1\}\Delta\cdots\Delta\{x_{2n}\}$, and the sequence $(G^0_n)_{n\in\mathbb N}$ is a filtration of $G^0$ witnessing that it is a $k_\omega$-group.

    Moreover, $G^0$ is contractible as witnessed by the null-homotopy
    $$H\colon G^0\times[0,1]\to G^0,\,(F,t)\mapsto\bigdelta_{x\in F}\{tx\}.$$
    Indeed $H(F,1)=F$, $H(F,0)=\varnothing$ (since an even number of the same element completely cancels in the iterated symmetric difference) and $H$ takes values in $G^0$ since $F$ has an even number of elements and elements generally only cancel in pairs in the iterated symmetric difference. It remains to verify that $H\colon G^0\times [0,1]\to G^0$ is indeed continuous. Note that the map $[0,1]\to C([0,1],G)$, given by $$x\mapsto(t\mapsto\{tx\}),$$ is continuous. $C([0,1],G)$, equipped with the compact-open topology and pointwise operations, is a Boolean topological group, so that the map above extends to a continuous group homomorphism $\Phi\colon G\to C([0,1],G)$ by the universal property of $G$, which is given by $F\mapsto(t\mapsto\bigdelta_{x\in F}\{tx\})$. Since $[0,1]$ is (locally) compact, the adjoint function $G\times [0,1]\to G$ is continuous and its restriction contracts $G^0$ to the identity, as desired.
\end{example}

Applying Theorem \ref{thm: extreme amenability in abelian case}, we obtain that $G^0$ is an Abelian $k_\omega$-group, which is extremely amenable and thus conclude the proof of Theorem \ref{thm from introduction: abelian example}. In particular, there exists an Abelian $k_\omega$-group that admits no free action on a compact space, answering both \cite[Question 4]{pestov2007forty} and \cite[Question 5]{pestov2007forty} in the negative.

\begin{corollary}\label{cor: there is an Abelian, k_omega, extremely amenable group}
    There exists an extremely amenable, Abelian $k_\omega$-group.
\end{corollary}
\begin{proof}
    Consider $G^0$ as in Example \ref{example: free boolean topological group over [0,1]}. It is a contractible, Boolean $k_\omega$-group. It follows from Theorem \ref{thm: extreme amenability in abelian case} that it is extremely amenable.
\end{proof}

\section{\texorpdfstring{The universal minimal flows of $\SUi$, $\SOi$ and $\Spi$}{The minimal flows of SU(infinity), SO(infinity) and Sp(infinity)}}
\label{section: SU(infty) is not extremely amenable}
In this section, we first prove that some unions of compact groups, equipped with the final topology, are not extremely amenable; in particular, we show that the groups $\SUi$, $\SOi$ and $\Spi$ are not extremely amenable, answering \cite[Question 19]{pestov2007forty}. We then improve this result by showing that the universal minimal flows of $\SUi$, $\SOi$ and $\Spi$ are nonmetrizable. Let us first explain the intuitive idea behind this argument. As in Lemma \ref{lemma: G-action on inverse limit}, suppose that $G=\bigcup_{i\in\mathbb N}G_i$ is an increasing union of locally compact groups, equipped with the final topology, and that, for every $i$, we have a $G_i$-flow $X_i$ and a morphism of $G_i$-flows $f_i\colon X_{i+1}\to X_i$ (where $G_i$ acts on $X_{i+1}$ by restricting the $G_{i+1}$-action). Then $X=\varprojlim _iX_i$ is a $G$-flow such that the projection $X\to X_i$ is $G_i$-equivariant for every $i$. If, for some index $i$, the action of $G_i$ on $X_i$ has no fixed points, then, by equivariance, the action of $G_j$ on $X_j$ for every $j>i$ as well as the action of $G$ on $X$ have no $G_i$-fixed points. In particular, $G\curvearrowright X$ has no fixed points and thus $G$ is not extremely amenable.

When $G=\SUi$, $\SOi$ or $\Spi$ we will, using a result of Oliver \cite[Theorem 4 and Proposition 8]{Oliver1976}, restated above as Theorem \ref{thm: fixed point free actions by Oliver}, obtain a smooth action without fixed points $G_0\curvearrowright X_0$ on a smooth disk. Then, using the existence of equivariant CW structures, a technical result due to Illman \cite[Corollary 7.2]{Illman1983}, restated above as Theorem \ref{thm: illman G-CW complex structure}, we will extend the action backwards through the chain $(G_i)_{i\in\mathbb N}$ to smooth actions $G_i\curvearrowright X_i$ on smooth manifolds, with $G_i$-equivariant projections $X_{i+1}\to X_i$, in Proposition \ref{prop: equivariant maps between Oliver disks}. As a consequence, we will obtain the non-extreme amenability of $\SUi$, $\SOi$ and $\Spi$ in Corollary \ref{cor: non-extreme amenability of SU(infinity) and friends}.

We will then prove a criterion for the nonmetrizability of the universal minimal flow of a $k_\omega$-group in terms of the existence of meager orbits in Theorem \ref{thm: nonmetrizable UMF for k_omega groups}. As an application of this, we will obtain that the universal minimal flows of $\SUi$, $\SOi$ and $\Spi$ are nonmetrizable in Corollary \ref{cor: SUi, SOi and Spi have nonmetrizable UMF}.

\subsection{\texorpdfstring{$\SUi$, $\SOi$ and $\Spi$ are not extremely amenable}{The three direct limits of classical Lie groups are not extremely amenable}}
We need the next proposition to equivariantly extend the construction from Theorem \ref{thm: fixed point free actions by Oliver} through a chain of compact Lie groups $(G_i)_{i\in\mathbb N}$.

\begin{proposition}\label{prop: equivariant maps between Oliver disks}
    Let $K\leq L$ be two compact Lie groups and let $D_K$, $D_L$ be the disks produced by Theorem \ref{thm: fixed point free actions by Oliver}. Then there exists a continuous, $K$-equivariant map $D_L\to D_K$, where the action $K\curvearrowright D_L$ is the restriction of the $L$-action.
\end{proposition}
\begin{proof}
    By Theorem \ref{thm: illman G-CW complex structure}, $D_L$ admits a $K$-CW complex structure. If $K/H\times D^n$ is a cell in the $K$-CW complex structure of $D_L$, it is stabilized by $H$, so that in particular the fixed-point set $D_L^H$ is nonempty. It follows that $H\in\mathscr F(L)$ by Theorem \ref{thm: fixed point free actions by Oliver} and $H\in\mathscr F(K)$ by \eqref{eq: inclusion of mathscr F}.

    We construct a $K$-equivariant map $D_L\to D_K$ by induction over the skeleta. For a cell $K/H$ in the $0$-skeleton of $D_L$, choose a point $\ast\to D_K^H$ and obtain a $K$-equivariant map $K/H\to D_K$ by equivariance. Inductively, suppose that we have defined our map on the $(q-1)$-skeleton and want to extend it to the $q$-skeleton. If $K/H\times D^q$ is a $q$-cell in $D_L$, the attaching map and the previous stage define a $K$-equivariant map $K/H\times S^{q-1}\to D_K$. To extend this $K$-equivariantly along the inclusion $K/H\times S^{q-1}\subseteq K/H\times D^q$ is, by equivariance, equivalent to extending the restriction $S^{q-1}\to D_K^H$ to the $H$-fixed points along the inclusion $S^{q-1}\subseteq D^q$ (cf. Remark \ref{remark: attaching maps in G-CW-complex}). As $D^H_K$ is contractible by Theorem \ref{thm: fixed point free actions by Oliver}, this is possible.
\end{proof}
\begin{remark}
    The construction of this equivariant map is an instance of the same type of argument as in the proof of Proposition \ref{prop: fixed point in action of weakly contractible groups}, namely (equivariant) obstruction theory in which all the obstructions trivially vanish.
\end{remark}

We now have all the ingredients required to state and prove the first main result of this section, of which the non-extreme amenability of $\SUi$ and the other stable groups will be an immediate corollary.

\begin{theorem}\label{thm: inducitve limit is not extremely amenable}
    Let $G_0\subseteq G_1\subseteq G_2\subseteq\ldots$ be an increasing sequence of compact Lie groups, and equip $G=\bigcup_{i\in\mathbb N} G_i$ with the final topology. Suppose that, for some $j\in\mathbb N$, either $G^0_j$ is not Abelian or $G_j/G_j^0$ is not solvable. Then there exists a compact $G$-space $G\curvearrowright X$ such that its set of $G_j$-fixed points is empty. In particular, $G$ is not extremely amenable.   
\end{theorem}
\begin{proof}
    By removing finitely many groups from the sequence $(G_i)_{i\in\mathbb N}$, if needed, which does not change the direct limit of the sequence, we can assume that either $G_0^0$ is not Abelian or that $G_0/G_0^0$ is not solvable. For every $j$, let $D_j=D_{G_j}$ be the disk produced by Theorem \ref{thm: fixed point free actions by Oliver}, equipped with its smooth $G_j$-action. Also, for every $j$, let $f_j\colon D_{j+1}\to D_j$ be the $G_j$-equivariant map produced by Proposition \ref{prop: equivariant maps between Oliver disks}. Then, by Lemma \ref{lemma: G-action on inverse limit}, $D=\varprojlim_j D_j$ is a $G$-flow with $G_j$-equivariant projections $X\to D_j$ for every $j$. Since the action of $G_0$ on $D_0$ has no $G_0$-fixed points, by Theorem \ref{thm: fixed point free actions by Oliver}, we also have that the action of $G$ on $D$ has no $G_0$-fixed points, by equivariance of the projection. In particular, $G$ is not extremely amenable.
\end{proof}

Question 19 of \cite{pestov2007forty} asked explicitly whether $\SUi$, equipped with the final topology, is extremely amenable. A negative answer is an immediate corollary of Theorem \ref{thm: inducitve limit is not extremely amenable}, which also establishes the first half of Theorem \ref{thm from introduction: not EA}.

\begin{corollary}\label{cor: non-extreme amenability of SU(infinity) and friends}
    The groups $\SUi$, $\SOi$ and $\Spi$, equipped with the final topology with respect to their usual filtrations, are not extremely amenable. 
\end{corollary}
\begin{proof}
    The groups $\SU(2)$, $\SO(3)$ and $\Sp(1)\cong\SU(2)$ are not Abelian, so that the claim follows immediately from an application of Theorem \ref{thm: inducitve limit is not extremely amenable}.
\end{proof}

\subsection{\texorpdfstring{The universal minimal flows of $\SUi$, $\SOi$ and $\Spi$ are nonmetrizable}{The three direct limits of classical Lie groups have nonmetrizable universal minimal flows}}
The goal of this subsection is strengthening the results of the previous subsection by showing that the universal minimal flows of $\SUi$, $\SOi$ and $\Spi$ are nonmetrizable. We will need the following easy observation about transitive flows of compact groups.

\begin{lemma}\label{lemma: centralizers and normalizers}
    Suppose that $K$ is a compact group acting transitively on a compact space $X$, so that $X\cong K/L$ for a closed $L\leq K$. Then the centralizer of (the image of) $K$ in $\Homeo(X)$, where the latter is equipped with the compact-open topology, is a compact group isomorphic to $N_K(L)/L$.
\end{lemma}
\begin{proof}
    Let $C=C_{\Homeo(X)}(K)$ be the centralizer of $K$ in $\Homeo(X)$. If $f\in\Homeo(X)$ commutes with the $K$-action, that is if $f\in C$, then $f$ is determined by the value $f(L)$, by transitivity of the $K$-action and equivariance of $f$. Write $f(L)=aL$ for some $a\in K$ and note that, since $f$ commutes with $K$, we have $$aL=f(L)=f(lL)=lf(L)=laL,$$ for every $l\in L$. In other words $a^{-1}La\subseteq L$ and similarly $a^{-n}La^n\subseteq L$ for every $n$. The closure of $\{a^n\mid n\in\mathbb N\}$ in $K$ is a compact subsemigroup of a compact group, so it must be a compact group itself. The subspace $\{a\mid a^{-1}La\subseteq L\}$ is closed as well, so it follows that $a La^{-1}\subseteq L$ and then $a^{-1} L a=L$, which means that $a\in N_K(L)$. In the other direction, given $a\in N_K(L)$, we obtain a $K$-equivariant homeomorphism of $X\cong K/L$ by $kL\mapsto ka^{-1}L$. We have thus obtained a surjective continuous homomorphism $\Phi\colon N_K(L)\to C$ with kernel $L$. The induced map $N_K(L)/L\to C$ is then a homeomorphism, being a continuous bijection from a compact space onto a Hausdorff space. 
\end{proof}

We now apply the previous lemma to show that $\SU(n)x$ has empty interior in $X$, whenever $\SUi\curvearrowright X$ is a nontrivial minimal $\SUi$-flow. We write the next result for $\SUi$ for concreteness, but we note that a more general statement can be extracted from its proof, see Proposition \ref{prop: general statement about meager orbits}, which in particular applies to $\SOi$ and $\Spi$ as well. As a corollary we immediately obtain that every nontrivial minimal flow for $\SUi$, $\SOi$ or $\Spi$ has meager orbits. If these groups were Polish groups, this would suffice to show that their universal minimal flows are nonmetrizable, by \cite[Theorem 1.2]{ben2017metrizable} and \cite[Proposition 14.1]{lyons2014random} (see also Theorem \ref{thm in appendix: nonmetrizable UMF if meager orbits}), but since $\SUi$ is not Polish, we will need to prove and apply Theorem \ref{thm: nonmetrizable UMF for k_omega groups} instead. The proof of the next proposition will use the minimal almost periodicity of $\SUi$, a folklore fact whose proof can be found in Appendix \ref{section: Bohr compactifications}.

\begin{proposition}\label{prop: meager orbits}
    Let $\SUi\curvearrowright X$ be a nontrivial minimal flow. Then for every $x\in X$ and $n\in\mathbb N$, the orbit $\SU(n) x$ has empty interior in $X$.
\end{proposition}

\begin{proof}
    Assume that, for some $x\in X$ and $n\in\mathbb N$, the interior $A=\mathrm{Int}(\SU(n) x)\neq\varnothing$ is nonempty. By minimality of the action and compactness of $X$, we can find finitely many $g_1,\ldots,g_r\in\SUi$ such that $X=g_1A\cup\ldots\cup g_rA$. Fix $n\leq N\in\mathbb N$ big enough so that $\SU(N)$ contains $g_1,\ldots,g_r$ and note that, since $A\subseteq\SU(n)x$, we have $X=g_1(\SU(n)x)\cup\ldots\cup g_r(\SU(n)x)=\SU(N)x$, in other words $\SU(N)$ acts transitively on $X$. Consider the group $G_N$ which is a copy of $\SUi$ shifted by $N$ coordinates, that is $G_N$ is the image of the continuous embedding $\SUi\to\SUi$ given by $A\mapsto\diag(I_N,A)$. The action of $\SUi$ on $X$ induces an action of $G_N$ on $X$, and it is clear by definition that the actions of $\SU(N)$ and $G_N$ on $X$ commute. It follows that, for $t\in G_N$, the homeomorphism $y\mapsto ty$ of $X$ belongs to the centralizer $C_N=C_{\Homeo(X)}(\SU(N))$, which is compact by Lemma \ref{lemma: centralizers and normalizers}. The map associating to $t\in G_N$ the homeomorphism $y\mapsto ty$ is thus a continuous group homomorphism from $G_N$ to the compact centralizer $C_N$, which must be trivial by Proposition \ref{prop: bohr compactifications}. It follows that $G_N$  acts trivially on $X$. It is easy to check that every element of $\SUi$ is conjugate to one of $G_N$, which implies that the action of $\SUi$ on $X$ is trivial, since its kernel contains the normal closure of $G_N$ in $\SUi$. This is a contradiction, concluding the proof.
\end{proof}

An immediate Baire category argument now gives meagerness of the full orbits $\SUi x$.

\begin{corollary}\label{cor: minimal SU(infty) flows have meager orbits}
    Every nontrivial minimal $\SUi$-flow has meager orbits.
\end{corollary}
\begin{proof}
    By Proposition \ref{prop: meager orbits}, for every $x\in X$ and $n\in\mathbb N$, $\SU(n)x$ has empty interior in $X$. Since $\SU(n)$ is compact and the action is continuous, $\SU(n)x$ is closed in $X$. It follows that, since $X$ is a Baire space, $\SUi x=\bigcup_{n\in\mathbb N}\SU(n)x$ is meager. 
\end{proof}

The proofs of Proposition \ref{prop: meager orbits} and Corollary \ref{cor: minimal SU(infty) flows have meager orbits} actually give the following general result:

\begin{proposition}\label{prop: general statement about meager orbits}
    Let $G=\bigcup_{n\in\mathbb N} G_n$ be a topological group written as a union of compact subgroups and equipped with the final topology with respect to the filtration $(G_n)_{n\in\mathbb N}$. Suppose that
    \begin{itemize}
        \item $G$ is not extremely amenable, that is there exists a nontrivial minimal $G$-flow, and
        \item for arbitrarily large $n$, the centralizer $C_G(G_n)$ contains a minimally almost periodic subgroup $T_n$ whose normal closure is dense in $G$.
    \end{itemize}
    Then, for every nontrivial minimal $G$-flow $X$, the subspace $G_nx$ has empty interior in $X$ for every $x\in X$ and $n\in\mathbb N$. In particular, every orbit of $X$ is meager.\qed
\end{proposition}

\begin{corollary}\label{cor: minimal SOi and Spi flows have meager orbits}
    Every nontrivial minimal $\SOi$-flow or $\Spi$-flow has meager orbits.    
\end{corollary}
\begin{proof}
    Apply Proposition \ref{prop: general statement about meager orbits}.
\end{proof}

The following is a criterion due to Zucker \cite{zucker2018direct} to establish the nonmetrizability of the universal minimal flow of a topological group.

\begin{proposition}[\protect{\cite[Proposition 2.7 and Proposition 2.8]{zucker2018direct}}]\label{prop: nonmetrizable UMF}
    Let $G$ be a topological group and suppose that there exists a minimal $G$-flow $X$, a neighborhood of the identity $V\subseteq G$ and a countable sequence of nonempty open sets $A_n\subseteq X$ such that $VA_n\cap VA_m=\varnothing$ for $n\neq m$. Then the universal minimal flow of $G$ is nonmetrizable.  
\end{proposition}

We show in the next lemma that if a $k_\omega$-group has a minimal flow with a meager orbit, then it satisfies the hypotheses of Proposition \ref{prop: nonmetrizable UMF}, so that its universal minimal flow is nonmetrizable. We will then use this result, in combination with Corollary \ref{cor: minimal SU(infty) flows have meager orbits} or Corollary \ref{cor: minimal SOi and Spi flows have meager orbits}, to establish the nonmetrizability of the universal minimal flows of $\SUi$, $\SOi$ and $\Spi$, concluding the proof of Theorem \ref{thm from introduction: not EA}.

\begin{theorem}\label{thm: nonmetrizable UMF for k_omega groups}
    Let $G$ be a $k_\omega$-group. If there exists a minimal $G$-flow with a meager orbit, then $M(G)$ is nonmetrizable.
\end{theorem}
\begin{proof}
    Since $G$ is a $k_\omega$-group, we can fix an increasing sequence $(K_i)_{i\in\mathbb N}$ of compact subspaces that determines the topology of $G$, meaning that $A\subseteq G$ is closed iff $A\cap K_i$ is closed for every $i$. By replacing $K_i$ with $K_i\cup K_i^{-1}\cup\{e\}$ if needed, we can assume without loss of generality that every $K_i$ is symmetric and contains the identity. Suppose now that $X$ is a minimal $G$-flow and that $x\in X$ is a point whose orbit $Gx$ is meager. Since $X$ is Baire and $K_ix\subseteq Gx$ for every $i$, it follows that $K_ix$ has empty interior for every $i$. Starting with $V_0=X$ we recursively construct open neighborhoods $V_i$ of $x$ and compact sets with nonempty interior $Q_i$ such that $$Q_i\subseteq V_i\setminus K_ix\text{ and }\overline{V_{i+1}}\subseteq V_i\setminus K_iQ_i.$$
    In order to do so, note that, since $K_ix$ has empty interior and $X$ is locally compact, $V_i\setminus K_ix$ must contain a compact neighborhood of some point, which we take as $Q_i$. Once $Q_i$ has been constructed, note that $x\not\in K_i Q_i$, since $K_i$ is symmetric and $Q_i\cap K_i x=\varnothing$. Regularity of $X$ gives $V_{i+1}$ with the required closure property.
    
    Our goal is to apply Proposition \ref{prop: nonmetrizable UMF}, so we will need to produce open sets $A_i\subseteq X$ and an open neighborhood $V\subseteq G$ of $e$, such that $VA_i\cap VA_j=\varnothing$ for $i\neq j$. We will take $A_i=\mathrm{Int}(Q_i)$ and construct $V$ by showing that the set $E$ of group elements that must be avoided by $V$ is closed. Toward this goal, let $T_i=\overline{\bigcup_{j>i}Q_j}$ and note that, by construction, $T_i$ is a compact subspace with $T_i\subseteq\overline{V_{i+1}}$. Let $E$ be the set of elements of $G$ that move a point of some $Q_i$ into the corresponding $T_i$, that is $$E=\bigcup_{i\in\mathbb N}\{g\in G\mid gQ_i\cap T_i\neq\varnothing\}.$$
    Note that, since the sequence $(K_i)_{i\in\mathbb N}$ is increasing, if $g\in K_n$ and $i\geq n$, then $gQ_i\subseteq K_iQ_i$. It follows that $$E\cap K_n=\bigcup_{i<n}\{g\in K_n\mid gQ_i\cap T_i\neq\varnothing\}.$$
    The sets on the right hand side are the projections onto $K_n$ of the closed subsets $\{(g,q)\in K_n\times Q_i\mid gq\in T_i\}$ of the compact spaces $K_n\times Q_i$, which implies that $E\cap K_n$ is closed for every $n$. Since the topology of $G$ is determined by the filtration $K_n$, this means that $E$ is closed in $G$. We can then take as $V$ any neighborhood of the identity in $G$ such that $V^{-1}V\cap E=\varnothing$, which exists since $e\not\in E$, $E$ is closed and $(g,h)\mapsto g^{-1}h$ is continuous at $(e,e)$. Now, if $A_i=\mathrm{Int}(Q_i)$, we cannot have $VA_i\cap VA_j\neq\varnothing$ for $i<j$, because then we would have $va_i=wa_j$ with $v,w\in V$, $a_i\in A_i$ and $a_j\in A_j$, which in turn would give $w^{-1}vQ_i\cap Q_j\neq\varnothing$, contradicting $V^{-1}V\cap E=\varnothing$. We have thus established that $VA_i\cap VA_j=\varnothing$ for $i\neq j$, so that the nonmetrizability of $M(G)$ follows from Proposition \ref{prop: nonmetrizable UMF}.
\end{proof}

The following remark can be obtained as an immediate consequence of \cite[Proposition 5.6 and Corollary 5.7]{basso2021topological}, but we include a short proof for completeness.

\begin{remark}
    The obstruction to the metrizability of $M(G)$ in Theorem \ref{thm: nonmetrizable UMF for k_omega groups} can be made more explicit. Suppose that $G$ is a topological group and $X$ is a minimal $G$-flow such that there exist a sequence $(A_i)_{i\in\mathbb N}\subseteq X$ of open sets and a neighborhood of the identity $V\subseteq G$ such that $VA_i\cap VA_j=\varnothing$ for $i\neq j$. The proof of \cite[Proposition 2.8]{zucker2018direct} gives a closed $B\subseteq S_G(X)$ and a continuous surjection $g\colon B\to\beta\mathbb N$, where $S_G(X)$ is the universal highly proximal extension of $X$, as defined in \cite[Page 2]{zucker2018direct}. By \cite[Proposition 2.7]{zucker2018direct} $S_G(X)$ is minimal, since $X$ is minimal. If $\pi\colon M(G)\to S_G(X)$ is a factor map, then $C=\pi^{-1}(B)$ is a closed subset of $M(G)$ mapping continuously (through $f=g\circ \pi$) onto $\beta\mathbb N$. For each $n\in\mathbb N$ pick $c_n\in f^{-1}(n)$ and note that, by the universal property of $\beta\mathbb N$, the map $n\mapsto c_n$ extends to a continuous map $s\colon\beta \mathbb N\to C$. Since $f\circ s$ is the identity on the dense subset $\mathbb N$, it is the identity on $\beta\mathbb N$, showing that $\beta\mathbb N$ embeds into $M(G)$. As a consequence, if $G$ is a $k_\omega$-group and there exists a minimal $G$-flow with a meager orbit, then $M(G)$ contains a subspace homeomorphic to $\beta\mathbb N$ (and, in particular, $M(G)$ is nonmetrizable).
\end{remark}

\begin{corollary}\label{cor: SUi, SOi and Spi have nonmetrizable UMF}
    The universal minimal flows of $\SUi$, $\SOi$ and $\Spi$ are nonmetrizable.
\end{corollary}
\begin{proof}
    Let $X$ be a nontrivial minimal $G$-flow, for $G=\SUi$, $\SOi$ or $\Spi$, respectively, which exists since those groups are not extremely amenable by Corollary \ref{cor: non-extreme amenability of SU(infinity) and friends}. By Corollary \ref{cor: minimal SU(infty) flows have meager orbits} in the first case or Corollary \ref{cor: minimal SOi and Spi flows have meager orbits} in the latter cases, $X$ has meager orbits. The theorem now follows immediately from Theorem \ref{thm: nonmetrizable UMF for k_omega groups}.
\end{proof}

\subsection{\texorpdfstring{The case of $\Oi$ and $\Ui$}{The case of O(infinity) and U(infinity)}}
We show in this subsection that $\Ui$ and $\Oi$ also have nonmetrizable universal minimal flows. 

\begin{remark}
    The groups $\Ui$ and $\Oi$ are neither extremely amenable nor minimally almost periodic (unlike their special counterparts considered above, see Appendix \ref{section: Bohr compactifications}), since for both of them the determinant is a nontrivial, continuous group morphism to a compact group: $S^1$ and $\{-1,1\}$, respectively. In particular, the conclusion of Proposition \ref{prop: general statement about meager orbits} does not hold for $\Ui$ and $\Oi$, as can be seen by considering again the action on either $S^1$ or $\{-1,1\}$ via the determinant.
\end{remark}

While it is not true, as per the previous remark, that every nontrivial minimal $\Ui$- or $\Oi$-flow has meager orbits, a small modification of Proposition \ref{prop: meager orbits} can be used to produce one such flow, in order to apply Theorem \ref{thm: nonmetrizable UMF for k_omega groups} and conclude that the universal minimal flows of $\Ui$ and $\Oi$ are nonmetrizable. We write the proof for $\Ui$ and its canonically embedded subgroup $\SUi$, but the argument for $\Oi$ is identical, by using $\SOi$ instead. The argument is the same as in the proof of Proposition \ref{prop: meager orbits}, so we will be light on details.

\begin{proposition}\label{prop: meager orbits for U(infinity) and O(infinity)}
    Suppose $\Ui\curvearrowright X$ is a minimal flow such that the induced action $\SUi\curvearrowright X$ is nontrivial. Then, for every $x\in X$ and $n\in\mathbb N$, the orbit $\U(n)x$ has empty interior. In particular, every orbit $\Ui x$ is meager.
\end{proposition}
\begin{proof}
    Suppose for a contradiction that, for some $n\in\mathbb N$ and $x\in X$, the orbit $\U(n) x$ has nonempty interior. As in the proof of Proposition \ref{prop: meager orbits}, there exists $n\leq N\in\mathbb N$ such that $\U(N)$ acts transitively on $X$. As in the proof of Proposition \ref{prop: meager orbits}, the action of $\U(N)$ commutes with the action of the copy of $\SUi$ shifted by $N$ coordinates, so that the action of the latter takes place in the compact centralizer obtained from Lemma \ref{lemma: centralizers and normalizers} and is therefore trivial by Proposition \ref{prop: bohr compactifications}. The kernel of this action is normal in $\Ui$, so that it contains all of $\SUi$, contradicting the assumption on the nontriviality of the induced $\SUi$-action. This shows that $\U(n) x$ has empty interior for every $n\in\mathbb N$ and $x\in X$, and an immediate Baire category argument shows that every $\Ui$-orbit is meager.
\end{proof}

We can now use Theorem \ref{thm: inducitve limit is not extremely amenable} to produce a minimal flow of $\Ui$ (respectively $\Oi$) such that the induced action of $\SUi$ (respectively $\SOi$) is nontrivial.

\begin{theorem}
    The universal minimal flows of $\Ui$ and $\Oi$ are nonmetrizable.
\end{theorem}
\begin{proof}
    By using Theorem \ref{thm: inducitve limit is not extremely amenable} with the chain $\SU(2)\subseteq\U(2)\subseteq\U(3)\subseteq\ldots$ (respectively the chain $\SO(3)\subseteq\Or(3)\subseteq\Or(4)\subseteq\ldots$) we can produce a $\Ui$-flow $X$ with no $\SU(2)$-fixed point (respectively a  $\Oi$-flow $X$ with no $\SO(3)$-fixed point). Taking a minimal subflow of $X$ produces a minimal $\Ui$-flow without $\SU(2)$-fixed points, which we still denote by $X$ (respectively a minimal $\Oi$-flow without $\SO(3)$-fixed points). In particular, the induced action $\SUi\curvearrowright X$ (respectively the induced action $\SOi\curvearrowright X$) is nontrivial. It follows from Proposition \ref{prop: meager orbits for U(infinity) and O(infinity)} that every orbit of $\Ui\curvearrowright X$ (respectively of $\Oi\curvearrowright X$) is meager. An application of Theorem \ref{thm: nonmetrizable UMF for k_omega groups} now concludes the proof.
\end{proof}

\section{\texorpdfstring{$\SUi$, $\SOi$ and $\Spi$ admit no free action on a compact space}{SU(infinity), SO(infinity) and Sp(infinity) admit no free action on a compact space}} \label{section: SU(infty) does not act freely on a compact space}

In this section, we prove that the classical groups $\SOi$, $\SUi$ and $\Spi$ admit no free action on a compact space, providing more counterexamples to \cite[Question 4]{pestov2007forty}. This will involve techniques from homotopy theory, in particular relying on the infinite loop space structures that these classical groups admit. More precisely, using work of McGibbon and Zabrodsky extending Miller's resolution of the Sullivan conjecture, we obtain a general non-existence criterion for equivariant maps out of a class of infinite loop spaces in Proposition \ref{prop: obstructing equivariance}. From this we deduce a Borsuk--Ulam result for $\mathbb R^n$-valued functions on such spaces (Lemma \ref{lemma: borsuk-Ulam style lemma for SU(infty)}). It is then straightforward to deduce the main result along the lines of Proposition \ref{prop: fixed point in action of weakly contractible groups}. Extensions of the Sullivan conjecture have previously been successfully applied to a different problem in topological dynamics in the breakthrough paper \cite{dranishnikov2025free}.

\begin{lemma}[Zabrodsky Lemma]
Let $F\to E\to B$ be a based fiber bundle where $B$ is a connected CW complex. If $Y$ is a pointed connected space such that $\mathrm{Map}_{\ast}(F,Y)$ is weakly contractible, then $\mathrm{Map}_{\ast}(B,Y)\to\mathrm{Map}_{\ast}(E,Y)$ is a weak equivalence.
\end{lemma}
\begin{proof}
This is a standard argument by induction on the skeleta of $B$, cf. \cite[Lemma 4']{McGibbon1996}.
\end{proof}

\begin{proposition}\label{prop: obstructing equivariance}
    Let $G\neq1$ be a finite nilpotent group and $X$ a connected $G$-space whose fundamental group is torsion and which admits the structure of an infinite loop space homotopy-equivalent to a CW complex. If $Y$ is a finite, simply connected $G$-CW complex whose $G$-action is free and nilpotent, then there does not exist a $G$-equivariant map $f\colon X\rightarrow Y$.
\end{proposition}
\begin{remark}
    This proposition and its proof may be extended to the homotopy-coherent setting mutatis mutandis.
\end{remark}
\begin{proof}
    Assume that there exists a $G$-equivariant map $f\colon X\rightarrow Y$, and make an implicit choice of basepoints. This induces a map of (based) fiber bundles (here, $EG\rightarrow BG$ is a universal principal $G$-bundle and $(-)_{hG}=((-)\times EG)/G$ denotes our preferred model of the homotopy orbit space)
    \begin{equation}\label{diagram: homotopy orbit diagram}
        \begin{tikzcd}
            X\arrow[r]\arrow[d,"f"] & X_{hG}\arrow[r]\arrow[d,"f_{hG}"] & BG\arrow[d,"\mathrm{id}_{BG}"]\\
            Y\arrow[r]& Y_{hG}\arrow[r] & BG.
        \end{tikzcd}
    \end{equation}
    The LES of homotopy groups implies that $\pi_1(Y_{hG})\cong\pi_1(BG)=G$, since $Y$ is simply connected. The group $G$ acts nilpotently on the higher homotopy groups $\pi_n(Y)\cong\pi_n(Y_{hG}),\,n\ge2$ by assumption (for the identification of the $\pi_1$-action on $Y_{hG}$ with the monodromy action, see e.g. \cite[Theorem 1.5.2 and Proposition 1.5.4,(iii)]{May_Ponto2012}), so that $Y_{hG}$ is a nilpotent space. The freeness of the $G$-action, on the other hand, implies that $Y_{hG}\simeq Y/G$ is homotopy-equivalent to the (strict) orbit space, which is a finite CW complex by assumption.

    We may thus apply a theorem of McGibbon \cite[Theorem 3]{McGibbon1996}, giving that the space of based maps $\mathrm{Map}_{\ast}(X,Y_{hG}^{\wedge})$ is weakly contractible, where $(-)^{\wedge}$ denotes the profinite completion in the sense of Sullivan \cite[Section 3]{Sullivan1974} (cf. \cite[Chapter VI]{Bousfield_Kan1972}). The space $\mathrm{Map}_{\ast}(BG,Y_{hG}^{\wedge})$ is also weakly contractible by Zabrodsky's extension of the Sullivan conjecture (cf. \cite[Theorem 2(1)]{McGibbon1996}). It then follows by the Zabrodsky lemma that the space $\mathrm{Map}_{\ast}(X_{hG},Y_{hG}^{\wedge})$, too, is weakly contractible. The composite $X_{hG}\to Y_{hG}\to Y_{hG}^{\wedge}$ of $f_{hG}$ and the unit map is thus (based) null-homotopic, in particular it induces the zero map on $\pi_1$.
    
    However, we may also observe that $\pi_1(X_{hG})\rightarrow\pi_1(BG)=G$ is surjective, by the LES of homotopy groups and since $X$ is connected, so that $f_{hG}$ is non-zero on $\pi_1$ by the commutativity of $(\ref{diagram: homotopy orbit diagram})$ (as $G\neq1$). Moreover, the homomorphism $\pi_1(Y_{hG})\rightarrow\pi_1(Y_{hG}^{\wedge})$ is an equivalence since $Y_{hG}$ is a finite nilpotent CW complex \cite[Theorem 3.1]{Sullivan1974} (cf. \cite[Theorem 2.16]{Hilton_Mislin_Roitberg1975} for the hypothesis) and the source is already profinitely complete. This contradicts the previous conclusion, hence no such $f$ exists.
\end{proof}

To us, the following examples are of interest.

\begin{example}\label{ex: classical groups}
    The classical groups $\Ui$, $\SUi$, $\Oi$, $\SOi$ and $\Spi$ all admit infinite loop space structures, cf. \cite[(6.39)]{BoardmanVogt1973}. They also admit standard CW structures. Among these, all but $\Oi$ are connected, and all but $\Oi$ and $\Ui$ have finite fundamental group.
\end{example}

\begin{example}\label{ex: abelian topological groups}
    A (compactly generated) Abelian topological group admits the structure of an infinite loop space, cf. \cite{Segal1974}.
\end{example}

\begin{example}\label{ex: spheres}
    For any prime $p$, the free $C_p$-actions on an odd-dimensional sphere $S^{2n-1}$ of Example \ref{ex: equivariant spheres} are nilpotent, since they act via maps that are homotopic to the identity and thus trivial on $\pi_\ast(S^{2n-1})$. For the prime $p=2$, more precisely, the antipodal $C_2$-action on a sphere $S^n$ is nilpotent if and only if $n$ is odd.
\end{example}

\begin{lemma}\label{lemma: borsuk-Ulam style lemma for SU(infty)}
    For any prime $p$, any $C_p$-space $X$ as in Proposition \ref{prop: obstructing equivariance} and continuous map $F\colon X\to\mathbb R^n$, there exists an $x\in X$ with $F(x)=F(ax)$, where $a$ denotes a chosen generator of $C_p$.
\end{lemma}
\begin{proof}
    Assume that $F(x)\neq F(ax)$ for all $x\in X$. Let $V$ be the real vector space $\{(v_1,\dotsc,v_p)\in(\mathbb R^n)^p\vert v_1+\dotsc+v_p=0\}$ equipped with the $C_p$-action given by permuting the indices. Then $$f\colon X\to S(V),\,x\mapsto\frac{(F(a^{i+1}x)-F(a^ix))_{i=0,\dotsc,p-1}}{\lVert (F(a^{i+1}x)-F(a^ix))_{i=0,\dotsc,p-1}\rVert}$$ is a $C_p$-equivariant map. By post-composing with a $C_p$-equivariant equatorial inclusion if necessary, we may assume that $S(V)$ is simply connected with a nilpotent $C_p$-action (cf. Example \ref{ex: spheres}). The target is also a finite $C_p$-CW complex (cf. Example \ref{ex: equivariant spheres} and Remark \ref{remark: reduced regular representation}), so this contradicts Proposition \ref{prop: obstructing equivariance}. Thus, there exists an $x\in X$ such that $F(x)=F(ax)$.
\end{proof}
\begin{remark}
    The primary case of application below will be $X=\SUi$ with the $C_2$-action given by left multiplication with an element of order $2$. In this case, the algebro-topological argument that proves Borsuk--Ulam results by using a cup product obstruction (see e.g. \cite[Section 3.2, Exercise 3(b)]{Hatcher2002}) does not apply. (A similar analysis can also be carried out for odd primes.)
    
    Indeed, for large enough $n$, this element is contained in $\SU(n)$ and, in particular, defines a faithful complex $C_2$-representation of dimension $n$, which is equivalent to $\sigma^r\oplus1^s$ for some $r\ge1$ (not depending on $n$) and $s=n-r\ge0$, where $\sigma$ denotes the sign and $1$ the trivial representation. The $n$-dimensional complex vector bundle $\SU(n)\times_{C_2}\mathbb C^n\to\SU(n)/C_2$ is trivial on the one hand (it is classified by the null composite $\SU(n)/C_2\to BC_2\to BSU(n)$), and equivalent to $$r(L\otimes\mathbb C)\oplus s(\SU(n)/C_2\times\mathbb C)$$ on the other hand, where $L=\SU(n)\times_{C_2}\mathbb R$ denotes the line bundle associated to the principal $C_2$-bundle $\SU(n)\to\SU(n)/C_2$. Then using that Chern classes are stable invariants, we obtain $c_1(L\otimes\mathbb C)^r=0$, hence $w_1(L)^{2r}=0$ by reducing modulo $2$. Thus, there is no cup product obstruction that prevents the classifying map $\SU(n)/C_2\to BC_2\cong\mathbb{RP}^{\infty}$ from factoring through $\mathbb{RP}^m\subseteq\mathbb{RP}^{\infty}$ for $m\ge 2r-1$.
\end{remark}

We can now derive the main result of this section, which implies Theorem \ref{thm from introduction: SU(infty) has no free action on compact space}.

\begin{theorem}\label{thm: SU(infty) does not act freely on a compact space}
    Let $G$ be a connected topological group whose fundamental group is torsion and which admits the structure of an infinite loop space homotopy-equivalent to a CW complex. If $a\in G$ has order $p$ for some prime $p$, then every $G$-flow $X$ has a point fixed by $a$. In particular, $G$ admits no free action on a compact space.
\end{theorem}
\begin{proof}
    Assume that no point of $X$ is fixed by $a$. As in the proof of Proposition \ref{prop: fixed point in action of weakly contractible groups}, we may find a continuous function $F\colon X\to\mathbb R^n$ such that $F(x)\neq F(ax)$ for all $x\in X$. Fix an element $x_0\in X$. Considering $G$ as a $C_p$-space via the left multiplication by $a$ and the continuous function $G\to\mathbb R^n,\,g\mapsto F(gx_0)$, Lemma \ref{lemma: borsuk-Ulam style lemma for SU(infty)} implies that there is a $g\in G$ such that $F(gx_0)=F(agx_0)$, contradicting the given property of $F$. Thus, there exists a point of $X$ that is fixed by $a$.
\end{proof}
\begin{remark}
    In particular, by Example \ref{ex: abelian topological groups}, we may apply Theorem \ref{thm: SU(infty) does not act freely on a compact space} to recover that the identity component of the free Boolean topological group over $[0,1]$ (which has the homotopy type of a CW-complex since it is contractible) of Example \ref{example: free boolean topological group over [0,1]} admits no free action on a compact space.
\end{remark}

We can finally conclude the proof of Theorem \ref{thm from introduction: SU(infty) has no free action on compact space} as a corollary of Theorem \ref{thm: SU(infty) does not act freely on a compact space}, providing more counterexamples to Question 4 of \cite{pestov2007forty}.

\begin{corollary}\label{cor: SUi, SOi and Spi have no free action on a compact space}
The groups $\SUi$, $\SOi$ and $\Spi$ admit no free action on a compact space.
\end{corollary}
\begin{proof}
By Example \ref{ex: classical groups}, we may apply Theorem \ref{thm: SU(infty) does not act freely on a compact space}. These groups all have elements of order $2$, e.g. $\diag(-1,-1)\in\SU(2)\hookrightarrow\SUi$.
\end{proof}

\begin{remark}
Note that $\SUi$ is not weakly contractible, so that Corollary \ref{cor: SUi, SOi and Spi have no free action on a compact space} could not be obtained by applying Proposition \ref{prop: fixed point in action of weakly contractible groups}.
\end{remark}

\begin{remark}
    It follows a posteriori that the groups $\Oi$ and $\Ui$, to which Theorem \ref{thm: SU(infty) does not act freely on a compact space} does not directly apply, also admit no free action on a compact space, since they contain $\SOi$ and $\SUi$ respectively.
\end{remark}

\appendix
\section{Bohr compactifications}\label{section: Bohr compactifications}
In this appendix, we prove that $\SUi$, $\SOi$ and $\Spi$ are minimally almost periodic. This result is surely folklore, but we couldn't locate a published reference, so we include the proof for completeness. Recall that the \emph{Bohr compactification} of a topological group $G$ is a compact topological group $bG$ together with a continuous homomorphism $b\colon G\to bG$ with dense image, which is universal with respect to maps of $G$ into compact groups, meaning that if $f\colon G\to K$ is a continuous homomorphism from $G$ to a compact group $K$, then there exists a unique continuous homomorphism $h\colon bG\to K$ with $f=h\circ b$. A topological group $G$ is called \emph{minimally almost periodic} if all its continuous, finite-dimensional, unitary representations are trivial. Note that a topological group $G$ is minimally almost periodic if and only if $b G$ is trivial. In one direction, every continuous, finite-dimensional, unitary representation $G\to  U(d)$ factors through $bG$ by the universal property of the latter, so that $bG=\{1\}$ implies that all such representation of $G$ are trivial. Conversely, suppose that $G$ is minimally almost periodic. By the classical Peter--Weyl theorem (see for example \cite[Theorem 5.12]{Folland2016} for a textbook treatment), the finite-dimensional, unitary representations of $bG$ separate its points, since $bG$ is a compact group. Since all of those representations are trivial when composed with $b\colon G\to bG$, this is only possible if $bG=\{1\}$.
\begin{proposition} \label{prop: bohr compactifications}
    $\SUi$, $\SOi$ and $\Spi$ are minimally almost periodic. 
\end{proposition}
\begin{proof}
    Let $G$ be $\SUi$, $\SOi$ or $\Spi$, let $G_n$ be $\SU(n)$, $\SO(n)$ or $\Sp(n)$, respectively, for every $n$, and let $\rho\colon G\to U(V)$ be a continuous, finite-dimensional, unitary representation of $G$ on a complex vector space of dimension $d$. For every $n$, $\rho$ restricts to a continuous, finite-dimensional, unitary representation $\rho_n\colon G_n\to U(V)$ of $G_n$, which decomposes into a direct sum of irreducible representations since $G_n$ is a compact Lie group. To show that $\rho$ is trivial, it suffices to show that every such irreducible summand is trivial for sufficiently large $n$.
    
    Let $\rho_n^{\prime}\colon G_n\to U(W)$ with $W$ of dimension $e\le d$ be such an irreducible summand. For $n\ge5$, the associated Lie algebra $\mathfrak g_n$ is simple for all three families, hence the associated Lie algebra representation $d\rho_n^{\prime}\colon\mathfrak g_n\to\mathfrak u(W)$ is either trivial or faithful. In the latter case, $d^2\ge e^2=\dim\mathfrak u(W)\ge\dim\mathfrak g_n$ and this dimension is either $n^2-1$, $n(n-1)/2$ or $n(2n+1)$, depending on whether $G_n$ is $\SU(n)$, $\SO(n)$ or $\Sp(n)$, respectively. In particular, this inequality is impossible for $n$ sufficiently large, so that the Lie algebra representation $d\rho_n^{\prime}$ must be trivial. This implies that the Lie group representation $\rho_n^{\prime}$ is then also trivial, as desired.
\end{proof}

\section{Polish towers}\label{section: Polish towers}
By a result of Ben Yaacov, Melleray and Tsankov \cite[Theorem 1.2]{ben2017metrizable}, if $G$ is a Polish group with metrizable universal minimal flow $M(G)$, then $G\curvearrowright M(G)$ has a comeager orbit. Since, for flows of Polish groups, the image of a comeager orbit through a factor map is again comeager \cite[Proposition 14.1]{lyons2014random}, their result is often stated in the following equivalent form: 

\begin{theorem}\label{thm in appendix: nonmetrizable UMF if meager orbits}
    Let $G$ be a Polish group. If there exists a minimal $G$-flow with meager orbits, then $M(G)$ is nonmetrizable.   
\end{theorem}

We record in this appendix a small generalization of Theorem \ref{thm in appendix: nonmetrizable UMF if meager orbits} to topological groups which are equipped with the final topology with respect to a filtration by Polish groups, by showing that such a group must either be Polish, so that Theorem \ref{thm in appendix: nonmetrizable UMF if meager orbits} applies, or a $k_\omega$-group, so that Theorem \ref{thm: nonmetrizable UMF for k_omega groups} applies. This result is not used elsewhere in the paper, since Theorem \ref{thm: nonmetrizable UMF for k_omega groups} is applied directly to $\SUi$ and the other direct limits of compact groups, but it is of independent interest.

\begin{proposition}
    Let $G=\bigcup_{n\in\mathbb N}G_n$ be a group written as an increasing union of Polish subgroups $G_n$ and assume that the final topology with respect to the filtration $(G_n)_{n\in\mathbb N}$ is a group topology on $G$. If there exists a minimal $G$-flow with meager orbits, then the universal minimal flow $M(G)$ is nonmetrizable.
\end{proposition}
\begin{proof}
    Note that $G_n$ is closed in $G_{n+1}$ for every $n$, being a Polish subgroup of a Polish group. It follows from \cite[Theorem 4]{yamasaki1998inductive} (cf. \cite[page 1]{banakh2012direct}) that, since the final topology is a group topology on $G$, either there exists an $N$ such that $G_N$ is open in $G_n$ for every $n\geq N$, or $G_n$ is locally compact for every $n$. In the first case, $G_N$ must be open in $G$, since $G$ is equipped with the final topology, and since $G$ is separable, $G_N$ must have countable index in $G$. As a consequence, $G$ itself is Polish, being a countable disjoint union of cosets of $G_N$, each of which is open, and the result follows from Theorem \ref{thm in appendix: nonmetrizable UMF if meager orbits}.

    If instead every $G_n$ is locally compact, then they must be $k_\omega$-spaces, being second-countable, locally compact spaces. It follows that $G$ itself is a $k_\omega$-space, since it has the final topology with respect to a countable filtration by $k_\omega$-subspaces. An application of Theorem \ref{thm: nonmetrizable UMF for k_omega groups} concludes the proof.
\end{proof}

\bibliographystyle{amsplain}
\bibliography{main}

\end{document}